\documentclass[12pt,a4paper]{article}
\usepackage{amsmath,amssymb,amsthm}
\usepackage{enumitem}
\usepackage{etoolbox}
\AtEndEnvironment{proof}{\par\nobreak}
\AfterEndEnvironment{theorem}{\medskip}
\AfterEndEnvironment{proposition}{\medskip}
\AfterEndEnvironment{lemma}{\medskip}
\AfterEndEnvironment{proof}{\medskip}
\usepackage{cite}
\BeforeBeginEnvironment{remark}{\medskip}
\AfterEndEnvironment{remark}{\medskip}
\usepackage{hyperref}
\DeclareMathOperator{\Id}{id}
\newcommand{\idea}[1]{#1}
\makeatletter\def\@fnsymbol#1{\ensuremath{\ifcase#1\or *\or \dagger\or \ddagger\fi}}\makeatother

\newtheorem{theorem}{Theorem}
\newtheorem{lemma}[theorem]{Lemma}
\newtheorem{proposition}[theorem]{Proposition}
\theoremstyle{remark}
\newtheorem{remark}[theorem]{Remark}

\newcommand{\eps}{\varepsilon}
\newcommand{\E}{\mathbb{E}}
\newcommand{\N}{\mathbb{N}}
\newcommand{\R}{\mathbb{R}}
\newcommand{\norm}[1]{\lVert #1 \rVert}
\newcommand{\abs}[1]{\lvert #1 \rvert}
\newcommand{\set}[1]{\left\{#1\right\}}
\newcommand{\co}{\colon}
\newcommand{\C}{\mathrm{C}}
\DeclareMathOperator{\rank}{rank}
\DeclareMathOperator{\tr}{tr}
\DeclareMathOperator{\adj}{adj}
\DeclareMathOperator{\dist}{dist}
\DeclareMathOperator{\spn}{span}
\newcommand{\order}{\mathcal{O}}

\title{Skeleton approximation in the\\ Chebyshev norm and Hilbert numbers}
\author{Mario Ullrich\thanks{Department of Quantum Computing \& Institute of Analysis, Johannes Kepler University Linz, Austria. Email: \texttt{mario.ullrich@jku.at}}}
\date{November 21, 2026}

\begin{document}
\maketitle
\enlargethispage{\baselineskip}

\begin{abstract}
We bound the Chebyshev-norm error of skeleton (cross, CUR) approximations of matrices by Hilbert numbers, the smallest s-numbers. For maximal-volume skeletons the factor is $(n+1)^2$, which is sharp, and it drops to the optimal order~$n$ for positive semidefinite matrices with $2n-1$ pivots and for pseudo-skeleton approximations from $2n-1$ rows and columns. Local maximality of the volume suffices, which can be achieved in polynomial time.
\end{abstract}

\section{Introduction}

Let $S\in\R^{M\times N}$ and $n\in\N$. For row and column index sets $I$, $J$ with $\abs I=\abs J=n$ and $\det S_{IJ}\ne0$, the \emph{skeleton approximation}
\[
L_{I,J}\;:=\;S_{:,J}\,S_{IJ}^{-1}\,S_{I,:}
\]
is a matrix of rank $n$ which coincides with $S$ on the rows $I$ and the columns $J$, see~\cite{goreinov1997theory}. We measure the error in the Chebyshev norm $\norm{S}_\C:=\max_{i,j}\abs{S_{ij}}$, which is the norm of $S\co\ell_1^N\to\ell_\infty^M$. If $\abs{\det S_{IJ}}$ is maximal among all $n\times n$ minors, then Goreinov and Tyrtyshnikov~\cite{goreinov2001maximal} proved
\begin{equation}\label{eq:GT01}
\norm{S-L_{I,J}}_\C\;\le\;(n+1)\,\sigma_n(S),
\end{equation}
with the singular values $\sigma_0(S)\ge\sigma_1(S)\ge\dots$, which was improved by de Hoog and Hegland~\cite{dehoog2023note} to
\begin{equation}\label{eq:dHH}
\norm{S-L_{I,J}}_\C\;\le\;(n+1)\Bigl(\sum_{k\le n}\sigma_k(S)^{-2}\Bigr)^{-1/2}.
\end{equation}
Schneider~\cite{schneider2010error} and Goreinov and Tyrtyshnikov~\cite{goreinov2011quasioptimality} proved the quasioptimality (see also~\cite[Thm.~5]{georgieva2017best})
\begin{equation}\label{eq:GT11}
\norm{S-L_{I,J}}_\C\;\le\;(n+1)^2\,a_n(S),
\end{equation}
where
\begin{equation}\label{eq:an}
a_n(S)\;:=\;\min\set{\norm{S-K}_\C\co K\in\R^{M\times N},\ \rank K\le n}
\end{equation}
is the error of best rank-$n$ approximation in the Chebyshev norm; see~\cite{georgieva2017best} for its properties, and Section~\ref{sec:impl} for the complexity of its computation. For tensors, quasioptimality of maximal-volume cross interpolation was shown in~\cite{savostyanov2014quasioptimality}.

Finding a maximal-volume pair is NP-hard~\cite{ccivril2009selecting}, but local maximality suffices for all bounds below and can be achieved in polynomial time~\cite{miranian2003strong,osinsky2023polynomial}, see Section~\ref{sec:impl}, also for algorithms used in practice. For randomly chosen skeletons, error bounds are known in the Frobenius norm, see Section~\ref{sec:impl}, but, as far as we know, not in the Chebyshev norm; see~\cite{hamm2020perspectives,epperly2026randomized} for overviews of CUR decompositions and index selection. Maximal-volume selection is known as exact $D$-optimal design in statistics, and its relaxation from point sets to measures is the subject of the equivalence theorem of Kiefer and Wolfowitz~\cite{kiefer1960equivalence}. These designs are also behind recent results on sampling projections and sampling recovery in the uniform norm~\cite{krieg2024projections,bartel2024exact,neumayer2026sharp}, see also the survey~\cite{krieg2026acta}.

The two benchmarks in~\eqref{eq:GT01} and~\eqref{eq:GT11} are s-numbers of $S$, but $\sigma_n$ refers to $S\co\ell_2\to\ell_2$ and $a_n$ is the largest s-number of $S\co\ell_1\to\ell_\infty$. We show that the smallest s-number of $S\co\ell_1\to\ell_\infty$, the Hilbert number
\begin{equation}\label{eq:hn}
h_n(S)\;:=\;\sup\left\{\sigma_n(BSA)\co\ \begin{array}{l}\norm{A\co\ell_2^{n+1}\to\ell_1^N}\le1,\\[2pt] \norm{B\co\ell_\infty^M\to\ell_2^{n+1}}\le1\end{array}\right\},
\end{equation}
can be used instead. The s-numbers generalize the singular values to operators between Banach spaces; the approximation numbers are the largest and the Hilbert numbers the smallest s-numbers~\cite{pietsch1974snumbers,pietsch1987eigenvalues}, so $h_n(S)\le a_n(S)$, and conversely $a_n(T)\le e(n+1)\,h_n(T)$ for every operator $T$~\cite{ullrich2026bounds}. Moreover, $h_n(S)\le\sigma_n(S)$, since contractions $\ell_2\to\ell_1$ and $\ell_\infty\to\ell_2$ are also contractions $\ell_2\to\ell_2$.

\medskip\noindent
\textbf{New results.}
\begin{enumerate}[label=(\roman*),leftmargin=*]
\item \emph{Maximal-volume skeletons.} Every maximal-volume pair satisfies
\begin{equation}\label{eq:main}
\norm{S-L_{I,J}}_\C\;\le\;(n+1)^2\,H_n(h)\;\le\;(n+1)^2\,h_n(S),
\end{equation}
where $H_n(h)=(\sum_{k\le n}h_k(S)^{-2})^{-1/2}$ (Theorem~\ref{thm:maxvol}). This improves~\eqref{eq:GT11}, and it is never worse than $4(n+1)\,\sigma_{\lfloor n/2\rfloor}(S)$, see~\eqref{eq:h-sigma}. The factor $(n+1)^2$ is sharp up to constants (Theorem~\ref{thm:sharp}). In general, \eqref{eq:main} can be better than~\eqref{eq:GT01}--\eqref{eq:GT11} and the trivial bound $(n+1)\norm{S}_\C$ by arbitrarily large factors (Proposition~\ref{prop:example}). Versions of~\eqref{eq:main} with the Hilbert numbers of $S\co\ell_1\to\ell_2$ and $S\co\ell_2\to\ell_\infty$ give improvements for wide and tall matrices (Section~\ref{sec:weyl}).
\item \emph{Pseudo-skeleton approximation.} A rank-$n$ approximation from $2n-1$ rows and columns, with a truncated core and maximal projective volume, has error at most $4n\,h_n(S)$, which is of optimal order (Theorem~\ref{thm:over}); with $a_n$ in place of $h_n$, this is due to Osinsky and Zamarashkin~\cite{osinsky2018pseudo}.
\item \emph{Positive semidefinite matrices.} For such matrices, the maximal-volume skeleton can be taken to be principal, i.e.\ it is a Nystr\"om approximation. For this maximal-volume Nystr\"om approximation with $2n-1$ pivots, or with $n$ pivots for regularly decaying Hilbert numbers, the factor drops to order~$n$, which is optimal (Theorem~\ref{thm:psd}).
\end{enumerate}
\medskip

The bounds in (i)--(iii) are not covered by the bound $a_n\le e(n+1)h_n$ of~\cite{ullrich2026bounds}, which bounds the error of the best rank-$n$ approximation and uses contraction sketches instead of coordinate sketches; by Theorem~\ref{thm:sharp}, the factor $(n+1)^2$ for coordinate sketches cannot be reduced to the order~$n$ of contraction sketches.

Maximal-volume skeletons are treated in Section~\ref{sec:det}, pseudo-skeleton approximation in Section~\ref{sec:pseudo}, wide and tall matrices in Section~\ref{sec:weyl}, positive semidefinite matrices in Section~\ref{sec:psd}, examples in Section~\ref{sec:examples}, and the implementation in Section~\ref{sec:impl}.

\medskip\noindent
\textbf{Notation.} For a bounded linear operator $T\co X\to Y$ between Banach spaces, the approximation numbers $a_n(T\co X\to Y)=\inf\set{\norm{T-K}\co\rank K\le n}$, the Hilbert numbers $h_n(T\co X\to Y)$, defined as in~\eqref{eq:hn} with $\ell_1^N,\ell_\infty^M$ replaced by $X,Y$, and the singular values $\sigma_n(T)=a_n(T\co\ell_2\to\ell_2)$ are standard s-numbers~\cite{pietsch1974snumbers,pietsch1987eigenvalues,pinkus1985n}; we index them from $n=0$. These quantities depend on the spaces, which therefore usually have to be specified. We write $\Id_N$ for the identity matrix of order $N$, and $\Id_{:,J}$ and $\Id_{I,:}$ for its columns in $J$ and its rows in $I$. Here, $a_n(S)$ and $h_n(S)$ without further specification always refer to $S\co\ell_1^N\to\ell_\infty^M$, whose norm is the Chebyshev norm. Other spaces appear only in Sections~\ref{sec:weyl}, \ref{sec:psd} and~\ref{sec:examples} and in some proofs, where they are indicated explicitly.

\section{Maximal-volume skeletons}\label{sec:det}

For $1\le k\le\min\set{M,N}$ let
\begin{equation}\label{eq:Vk}
V_k(S)\;:=\;\max\set{\abs{\det S_{IJ}}\co I\subset\set{1,\dots,M},\ J\subset\set{1,\dots,N},\ \abs I=\abs J=k}
\end{equation}
be the maximal modulus of a $k\times k$ minor of $S$, and call $(I,J)$ a \emph{maximal-volume pair} of size $n$ if $\abs I=\abs J=n$ and $\abs{\det S_{IJ}}=V_n(S)$. The \emph{maximal-volume skeleton} is $L_{I,J}$ for such a pair. For $i\notin I$ and $j\notin J$, the Schur complement formula $\det\bigl(\begin{smallmatrix}S_{IJ}&S_{Ij}\\S_{iJ}&S_{ij}\end{smallmatrix}\bigr)=\det S_{IJ}\,(S_{ij}-S_{iJ}S_{IJ}^{-1}S_{Ij})$ gives $(S-L_{I,J})_{ij}=\pm\det S_{I\cup i,J\cup j}/\det S_{IJ}$, see~\cite{goreinov1997theory} or~\cite[Lemma~4]{georgieva2017best}, and all other entries of $S-L_{I,J}$ vanish, so that
\begin{equation}\label{eq:ratio}
\norm{S-L_{I,J}}_\C\;\le\;\frac{V_{n+1}(S)}{V_n(S)}
\end{equation}
for every maximal-volume pair~\cite{goreinov2001maximal}.

We prove the following bound in terms of Hilbert numbers.

\begin{theorem}\label{thm:maxvol}
Let $S\in\R^{M\times N}$ and $n\in\N$ with $V_{n+1}(S)>0$. Every maximal-volume pair $(I,J)$ of size $n$ satisfies
\[
\norm{S-L_{I,J}}_\C\;\le\;(n+1)^2\Bigl(\sum_{k=0}^nh_k(S)^{-2}\Bigr)^{-1/2}\;\le\;(n+1)^2\,h_n(S).
\]
\end{theorem}

The proof, and all other upper bounds below, rely on the following comparison of submatrices with Hilbert numbers by coordinate compressions.

\begin{lemma}\label{lem:compress}
Let $1\le p\le2\le q\le\infty$, $I\subset\set{1,\dots,M}$ and $J\subset\set{1,\dots,N}$. Then, for $k<\min\set{\abs{I},\abs{J}}$,
\[
\sigma_k(S_{IJ})\;\le\;\abs{J}^{1/p-1/2}\,\abs{I}^{1/2-1/q}\;h_k(S\co\ell_p\to\ell_q).
\]
\end{lemma}

\begin{proof}
Let $\gamma=\abs{J}^{1/p-1/2}\abs{I}^{1/2-1/q}$. The matrices $A=\abs{J}^{1/2-1/p}\Id_{:,J}$ and $B=\abs{I}^{1/q-1/2}\Id_{I,:}$ are contractions $\ell_2^{\abs{J}}\to\ell_p^N$ and $\ell_q^M\to\ell_2^{\abs{I}}$, since $\norm\xi_p\le\abs{J}^{1/p-1/2}\norm\xi_2$ for $\xi\in\R^{J}$ and $\norm{x_{I}}_2\le\abs{I}^{1/2-1/q}\norm{x}_q$, and $BSA=S_{IJ}/\gamma$. Let $P$ and $Q$ have the top $k+1$ right and left singular vectors of $BSA$ as columns. Then $AP$ and $Q^\top B$ are contractions as in~\eqref{eq:hn}, with $\ell_p^N,\ell_q^M$ and $k$ in place of $\ell_1^N,\ell_\infty^M$ and $n$, and $\sigma_k(BSA)=\sigma_k(Q^\top BSAP)\le h_k(S\co\ell_p\to\ell_q)$.
\end{proof}

\begin{proof}[Proof of Theorem~\ref{thm:maxvol}]
\idea{The cofactor estimate goes back to Goreinov and Tyrtyshnikov~\cite{goreinov2001maximal}, in the refined form of de Hoog and Hegland~\cite{dehoog2023note}. The new ingredient is the comparison of coordinate compressions with Hilbert numbers, as for contraction sketches in~\cite{ullrich2026bounds}.}
Let $T=S_{I'J'}$ be an $(n+1)\times(n+1)$ minor with $\abs{\det T}=V_{n+1}(S)>0$. By the cofactor formula (Cramer's rule), $(T^{-1})_{ji}=(-1)^{i+j}\det T_{-ij}/\det T$, where $T_{-ij}$ is $T$ without row $i$ and column $j$. Each $T_{-ij}$ is an $n\times n$ submatrix of $S$, so $\abs{\det T_{-ij}}\le V_n(S)$. Since the singular values of $T^{-1}$ are $\sigma_k(T)^{-1}$, we obtain
\[
\sum_{k=0}^n\sigma_k(T)^{-2}\;=\;\norm{T^{-1}}_{\mathrm F}^2\;\le\;(n+1)^2\,\frac{V_n(S)^2}{V_{n+1}(S)^2},
\]
i.e.
\[
\frac{V_{n+1}(S)}{V_n(S)}\;\le\;(n+1)\,\Bigl(\sum_{k=0}^n\sigma_k(T)^{-2}\Bigr)^{-1/2}.
\]
By Lemma~\ref{lem:compress} with $p=1$, $q=\infty$, we have $\sigma_k(T)\le(n+1)\,h_k(S)$ for $k\le n$. This gives $V_{n+1}(S)/V_n(S)\le(n+1)^2(\sum_{k\le n}h_k(S)^{-2})^{-1/2}$, and~\eqref{eq:ratio} and $\sum_{k\le n}h_k^{-2}\ge h_n^{-2}$ prove the theorem.
\end{proof}

A localized version of the proof shows that local maximality of $(I,J)$ suffices, see Section~\ref{sec:impl}. In the following we use the harmonic means
\[
H_n(t)\;:=\;\Bigl(\sum_{k=0}^nt_k^{-2}\Bigr)^{-1/2}
\]
of nonincreasing positive sequences $t=(t_k)$, so that Theorem~\ref{thm:maxvol} reads $\norm{S-L_{I,J}}_\C\le(n+1)^2H_n(h)$ with $h=(h_k(S))_k$. Since $t_n^{-2}\le\sum_{k\le n}t_k^{-2}\le(n+1)t_n^{-2}$,
\begin{equation}\label{eq:Hbounds}
\frac{t_n}{\sqrt{n+1}}\;\le\;H_n(t)\;\le\;t_n ,
\end{equation}
and if $t_k\le C(k+1)^{-\beta}$ for $k\le n$ with $C>0$, $\beta\ge0$, then $\sum_{k\le n}(k+1)^{2\beta}\ge(n+1)^{2\beta+1}/(2\beta+1)$ gives
\begin{equation}\label{eq:Hreg}
H_n(t)\;\le\;\sqrt{2\beta+1}\;C\,(n+1)^{-\beta-1/2}.
\end{equation}

If $h_k(S)\le C(k+1)^{-\beta}$ for $k\le n$, then Theorem~\ref{thm:maxvol} and~\eqref{eq:Hreg} give
\begin{equation}\label{eq:maxvol-reg}
\norm{S-L_{I,J}}_\C\;\le\;\sqrt{2\beta+1}\,C\,(n+1)^{3/2-\beta}.
\end{equation}
So for regularly decaying Hilbert numbers, $h_k\asymp(k+1)^{-\beta}$, the factor of $h_n$ is at most of order $n^{3/2}$. Theorem~\ref{thm:maxvol} is never worse than $4(n+1)\sigma_{\lfloor n/2\rfloor}(S)$, since
\begin{equation}\label{eq:h-sigma}
h_n(S)\;\le\;\frac{2\,\sigma_j(S)}{n-j+1}\qquad(0\le j\le n),
\end{equation}
which follows from Horn's inequality~\cite{pietsch1987eigenvalues}: for contractions $A,B$ as in~\eqref{eq:hn} and $i+k=n-j$, we have $\sigma_n(BSA)\le\sigma_i(B)\,\sigma_j(S)\,\sigma_k(A)$, and $\sigma_i(B)\le\norm{B}_{\mathrm F}/\sqrt{i+1}\le(i+1)^{-1/2}$, since $\norm{B}_{\mathrm F}^2=\E\norm{B\eps}_2^2\le1$ for a random sign vector~$\eps$; similarly for $A$, and $i,k$ are chosen as equal as possible.

The following example shows that the factor $(n+1)^2$ in Theorem~\ref{thm:maxvol} cannot be improved substantially.

\begin{theorem}\label{thm:sharp}
Let $n\ge3$, $m=n+1$, let $E_m$ be the all-ones matrix and
\[
T_n\;:=\;(E_m-2\Id_m)^{-1}\;=\;-\frac12\Bigl(\Id_m-\frac1{n-1}E_m\Bigr).
\]
Then $a_n(T_n)=h_n(T_n)=\frac1{n^2-1}$, while every skeleton approximation of rank $n$ satisfies $\norm{T_n-L_{I,J}}_\C=1$.
\end{theorem}

\begin{proof}
The identity for $T_n$ follows from $E_m^2=mE_m$. For $\abs I=\abs J=n$ let $i\notin I$ and $j\notin J$ be the remaining indices, so that $(T_n)_{IJ}=(T_n)_{-ij}$. By the cofactor formula, $\det(T_n)_{-ij}=\pm\det T_n\,(T_n^{-1})_{ji}$, and $T_n^{-1}=E_m-2\Id_m$ has entries $\pm1$; hence $\abs{\det(T_n)_{-ij}}=\abs{\det T_n}\ne0$, and by the Schur complement formula before~\eqref{eq:ratio} the only nonzero entry of $T_n-L_{I,J}$ is $(T_n-L_{I,J})_{ij}=\pm\det T_n/\det(T_n)_{-ij}=\pm1$. The spectrum of $T_n$ is $\set{-\frac12,\frac1{n-1}}$, so $\sigma_n(T_n)=\frac1{n-1}$, and Lemma~\ref{lem:compress} gives $h_n(T_n)\ge\sigma_n(T_n)/m=\frac1{n^2-1}$. Conversely, $\mathbf1^\top T_n^{-1}\mathbf1=m^2-2m=n^2-1$, so $T_n-\frac1{n^2-1}E_m$ is singular by the matrix determinant lemma, i.e.\ it has rank at most $m-1=n$, and its distance to $T_n$ in the Chebyshev norm is $\frac1{n^2-1}$. Hence $a_n(T_n)\le\frac1{n^2-1}$. Since $h_n\le a_n$, the claim follows.
\end{proof}

By Theorem~\ref{thm:sharp}, the factor $(n+1)^2$ in Theorem~\ref{thm:maxvol} and in~\eqref{eq:GT11} cannot be replaced by anything smaller than $n^2-1$. Since $h_n(T_n)=a_n(T_n)$, this holds for every s-number of $S\co\ell_1\to\ell_\infty$ in place of $h_n$, e.g.\ for its Weyl and Chang numbers; these should not be confused with the Hilbert numbers of $S\co\ell_1\to\ell_2$ and $S\co\ell_2\to\ell_\infty$ in Section~\ref{sec:weyl}, where the factor is smaller. Equivalently, the lower bound $a_n(S)\ge(n+1)^{-2}V_{n+1}(S)/V_n(S)$ of~\cite[Thm.~5]{georgieva2017best}, which together with~\eqref{eq:ratio} gives~\eqref{eq:GT11}, is attained by $T_n$ up to the factor $\frac{n+1}{n-1}$, since $V_{n+1}(T_n)=V_n(T_n)=\abs{\det T_n}$ by the proof of Theorem~\ref{thm:sharp}.

\section{Pseudo-skeleton approximation}\label{sec:pseudo}

The simplest way to use more rows and columns is a maximal-volume skeleton of size $m>n$, which has rank $m$. Theorem~\ref{thm:maxvol} with $m$ in place of $n$ and $h_k\le h_n$ for $k\ge n$ give
\[
\norm{S-L_{I,J}}_\C\;\le\;(m+1)^2\Bigl(\sum_{k=0}^mh_k(S)^{-2}\Bigr)^{-1/2}\;\le\;\frac{(m+1)^2}{\sqrt{m-n+1}}\,h_n(S),
\]
i.e.\ $4n^{3/2}h_n(S)$ for $m=2n-1$. With $a_n$ in place of $h_n$, Osinsky~\cite[Cor.~2.1]{osinsky2025dissertation} proved the bound $\frac{(m+1)^2}{m-n+1}\,a_n(S)$, i.e.\ $4n\,a_n(S)$ for $m=2n-1$, by combining the localized bound of de Hoog and Hegland~\cite{dehoog2023note} with the Eckart--Young theorem and the inequality between the harmonic and the arithmetic mean for the tail of the spectrum; for $m=n$ this is~\eqref{eq:GT11}. The bound with $h_n$ can be much better: for $S=\Id_N$ with $N\ge e^{c_0n}$ and $m=2n-1$, it is of order $\sqrt n$, while the bound with $a_n$ is at least $\frac{4n}3$ by Lemma~\ref{lem:identity} below.

A rank-$n$ approximation from more rows and columns, with the optimal order $n\,h_n$, is obtained with a truncated core~\cite{osinsky2018pseudo}. Let $\rank S\ge n$, $r,c\ge n$, let $(I,J)$ with $\abs I=r$, $\abs J=c$ maximize the projective volume $\prod_{k<n}\sigma_k(S_{IJ})$, and let
\[
\widetilde L_{I,J}\;:=\;S_{:,J}\,(S_{IJ})_n^+\,S_{I,:},
\]
where $(S_{IJ})_n^+$ is the pseudoinverse of the best rank-$n$ approximation of $S_{IJ}$. We use $\widetilde L_{I,J}$ to distinguish this approximation from the skeleton $L_{I,J}$ with square core; both have rank $n$. If $r=c=n$, then $\widetilde L_{I,J}=L_{I,J}$ and $(I,J)$ is a maximal-volume pair, so this is the algorithm of Section~\ref{sec:det}. If only one of $r,c$ equals $n$, say $r=n<c$, then $(S_{IJ})_n^+=S_{IJ}^+$, and $\widetilde L_{I,J}=S_{:,J}S_{IJ}^+S_{I,:}$ is a CUR approximation with $c$ columns and a rectangular core, which in general differs from the skeletons $L_{I,J'}$, $J'\subset J$. With $\gamma_{r,c}:=\sqrt{(1+\frac n{r-n+1})(1+\frac n{c-n+1})}$, Osinsky and Zamarashkin~\cite{osinsky2018pseudo} proved
\begin{equation}\label{eq:OZ}
\norm{S-\widetilde L_{I,J}}_\C\;\le\;\gamma_{r,c}\,\sigma_n(S).
\end{equation}

They also proved $\norm{S-\widetilde L_{I,J}}_\C\le\frac{(r+1)(c+1)}{\sqrt{(r-n+1)(c-n+1)}}\,a_n(S)$, i.e.\ $4n\,a_n(S)$ for $r=c=2n-1$~\cite[Thm.~8, Cor.~5]{osinsky2018pseudo}; the construction was announced in~\cite{zamarashkin2016new}. We show that $a_n$ can be replaced by the smaller $h_n$, with the same constant.

\begin{theorem}\label{thm:over}
Let $S\in\R^{M\times N}$ with $\rank S\ge n$ and $M,N\ge2n-1$, $n\in\N$, let $(I,J)$ with $\abs I=\abs J=2n-1$ maximize $\prod_{k<n}\sigma_k(S_{IJ})$ among all $(2n-1)\times(2n-1)$ submatrices, and $\widetilde L_{I,J}=S_{:,J}(S_{IJ})_n^+S_{I,:}$. Then
\[
\norm{S-\widetilde L_{I,J}}_\C\;\le\;4n\,h_n(S).
\]
\end{theorem}

\begin{proof}
\idea{As in the proof of~\cite[Thm.~8]{osinsky2018pseudo}, we localize~\eqref{eq:OZ}; the compression replaces their estimate by the Frobenius norm.}
Let $r,c\ge n$ and $(I,J)$ be as in~\eqref{eq:OZ}. The entry $(S-\widetilde L_{I,J})_{ij}$ depends only on $\hat S=S_{I\cup i,J\cup j}$ (with $I\cup i=I$ if $i\in I$, and likewise for $j$), and $(I,J)$ is also of maximal projective volume among the $r\times c$ submatrices of $\hat S$. Hence~\eqref{eq:OZ}, applied to $\hat S$, gives $\abs{(S-\widetilde L_{I,J})_{ij}}\le\gamma_{r,c}\,\sigma_n(\hat S)$. By Lemma~\ref{lem:compress} with $p=1$, $q=\infty$, $\sigma_n(\hat S)\le\sqrt{(r+1)(c+1)}\,h_n(S)$ (if $\hat S$ has only $n$ rows or columns, then $\sigma_n(\hat S)=0$), hence
\[
\norm{S-\widetilde L_{I,J}}_\C\;\le\;\gamma_{r,c}\sqrt{(r+1)(c+1)}\;h_n(S)\;=\;\frac{(r+1)(c+1)\,h_n(S)}{\sqrt{(r-n+1)(c-n+1)}}.
\]
With $t=r-n+1\ge1$ we have $(r+1)/\sqrt{r-n+1}=\sqrt t+n/\sqrt t\ge2\sqrt n$, with equality for $t=n$, i.e.\ $r=2n-1$; the same holds for $c$. So the right-hand side is minimal for $r=c=2n-1$, where it equals $4n\,h_n(S)$.
\end{proof}

\begin{lemma}\label{lem:identity}
Let $N>n$. Then $h_n(\Id_N)\asymp\frac1{n+1}$, and every maximal-volume skeleton of $\Id_N$ of size $n$ has error $\norm{\Id_N-L_{J,J}}_\C=1\asymp(n+1)\,h_n(\Id_N)$. Moreover, there is an absolute constant $c_0>0$ such that $a_n(\Id_N)\ge\frac13$ for $N\ge e^{c_0n}$, i.e.\ every rank-$n$ approximation of $\Id_N$ has Chebyshev error of order at least $(n+1)\,h_n(\Id_N)$.
\end{lemma}

\begin{proof}
The order of $h_n(\Id_N)$ is known~\cite{linde1985snumbers}, and every maximal-volume pair is of the form $(J,J)$ with $\Id_N-L_{J,J}$ the diagonal matrix with ones outside $J$. If $\norm{\Id_N-K}_\C<\frac13$ and $\rank K\le n$, then $K$ has diagonal entries larger than $\frac23$ and off-diagonal entries of modulus less than $\frac13$, so after scaling its rows to unit diagonal, its off-diagonal entries have modulus less than $\frac12$. Alon's bound on the rank of perturbed identity matrices~\cite[Thm.~2.1]{alon2009perturbed}, applied with $\eps=\max\set{\eps',N^{-1/2}}<\frac12$, where $\eps'$ is the largest off-diagonal modulus after scaling, gives $\rank K\ge\kappa\log N$ with an absolute constant $\kappa>0$. Hence $n\ge\kappa\log N$, which fails for $N\ge e^{c_0n}$ with $c_0=\max\set{2/\kappa,\log5}$. For the order of $a_n(\Id_N)$ see also Gluskin~\cite{gluskin1986octahedron} and, with explicit constants, \cite[Sect.~2.1.2]{osinsky2025dissertation}.
\end{proof}

The order~$n$ in Theorem~\ref{thm:over} cannot be improved by Lemma~\ref{lem:identity}, and our bound does not improve for $r,c>2n-1$, since the factor $(r+1)(c+1)/\sqrt{(r-n+1)(c-n+1)}$ is minimal at $r=c=2n-1$.

For $r=c=n$, \eqref{eq:OZ} is~\eqref{eq:GT01} and the bound in the proof is Theorem~\ref{thm:maxvol}. In this case $\gamma_{n,n}=n+1$ cannot be replaced by anything smaller than $n-1$, since $\norm{T_n-L_{I,J}}_\C=1=(n-1)\,\sigma_n(T_n)$ for the matrix of Theorem~\ref{thm:sharp}. We do not know whether $\gamma_{r,c}$ is sharp for larger $r,c$.

\section{Wide and tall matrices}\label{sec:weyl}

The Hilbert numbers of $S\co\ell_1\to\ell_2$ and $S\co\ell_2\to\ell_\infty$ lie between $h_n(S)$ and $\sigma_n(S)$, see~\eqref{eq:xy} below. They improve Theorems~\ref{thm:maxvol} and~\ref{thm:over} by at most the factors $\sqrt{n+1}$ and $\sqrt{2n}$, respectively, and both are attained up to constants in Proposition~\ref{prop:mixed-example}; they improve~\eqref{eq:GT01} for wide blocks with small entries. The proofs of Theorems~\ref{thm:maxvol} and~\ref{thm:over} give more, since only the norms of the coordinate compressions depend on the spaces. Between $\ell_1\to\ell_\infty$ and $\ell_2\to\ell_2$ there are the two mixed cases $S\co\ell_1^N\to\ell_2^M$ and $S\co\ell_2^N\to\ell_\infty^M$, with the Hilbert numbers
\begin{align*}
h_n(S\co\ell_1\to\ell_2)&\;=\;\sup\set{\sigma_n(SA)\co\norm{A\co\ell_2^{n+1}\to\ell_1^N}\le1},\\
h_n(S\co\ell_2\to\ell_\infty)&\;=\;\sup\set{\sigma_n(BS)\co\norm{B\co\ell_\infty^M\to\ell_2^{n+1}}\le1},
\end{align*}
since for $A\co\ell_2^{n+1}\to\ell_1^N$ the singular values of $BSA$ with a contraction $B\co\ell_2^M\to\ell_2^{n+1}$ are maximal if $B$ is the orthogonal projection onto the top $n+1$ left singular vectors of $SA$, and similarly in the second case. Since $\sigma_n(BS)=\sigma_n(S^\top B^\top)$ and $B\mapsto B^\top$ is an isometry between $\mathcal L(\ell_\infty^M,\ell_2^{n+1})$ and $\mathcal L(\ell_2^{n+1},\ell_1^M)$, we have $h_n(S\co\ell_2\to\ell_\infty)=h_n(S^\top\co\ell_1\to\ell_2)$. For operators into a Hilbert space the Hilbert numbers coincide with the Weyl numbers $x_n$ introduced in~\cite{pietsch1980weyl}, and for operators from a Hilbert space with the Chang numbers $y_n$ (also called dual Weyl numbers), see~\cite{pietsch1987eigenvalues}; note that these are not the Weyl and Chang numbers of $S\co\ell_1\to\ell_\infty$, which lie between $h_n(S)$ and $h_n(S\co\ell_1\to\ell_2)$ resp.\ $h_n(S\co\ell_2\to\ell_\infty)$. The lower bounds in the following follow from Lemma~\ref{lem:compress} with all indices, and the upper bounds as in the introduction:
\begin{equation}\label{eq:xy}
\begin{aligned}
\frac{\sigma_n}{\sqrt{NM}}&\le h_n(S)\le\min\set{h_n(S\co\ell_1\to\ell_2),\,h_n(S\co\ell_2\to\ell_\infty)},\\
\frac{\sigma_n}{\sqrt N}&\le h_n(S\co\ell_1\to\ell_2)\le\sigma_n,\qquad
\frac{\sigma_n}{\sqrt M}\le h_n(S\co\ell_2\to\ell_\infty)\le\sigma_n .
\end{aligned}
\end{equation}
They are the benchmarks for the maximal column and row errors: $h_n(S\co\ell_1\to\ell_2)\le a_n(S\co\ell_1\to\ell_2)=\min_{\rank K\le n}\max_j\norm{(S-K)_{:,j}}_2$, and $h_n(S\co\ell_2\to\ell_\infty)\le a_n(S\co\ell_2\to\ell_\infty)=\min_{\rank K\le n}\max_i\norm{(S-K)_{i,:}}_2$. Moreover, $h_n(S\co\ell_1\to\ell_2)\le\max_j\norm{s_j}_2$ for the columns $s_j$ of $S$, since $\norm{SA}_{2\to2}\le\norm{S}_{1\to2}\norm{A}_{2\to1}$. The lower bounds in~\eqref{eq:xy} are attained up to factors depending only on $n$: if $S\in\R^{(n+1)\times N}$ has unit columns and $SS^\top=\frac N{n+1}I$ (a unit-norm tight frame), then $\sigma_n(S)=\sqrt{N/(n+1)}$ and $h_n(S\co\ell_1\to\ell_2)\le1$.

We obtain the following refinements of Theorems~\ref{thm:maxvol} and~\ref{thm:over}.

\begin{proposition}\label{prop:refined}
Let $S\in\R^{M\times N}$ with $V_{n+1}(S)>0$. Every maximal-volume pair $(I,J)$ of size $n$ satisfies
\[
\norm{S-L_{I,J}}_\C\;\le\;(n+1)^{3/2}\min\Bigl\{H_n\bigl(h(S\co\ell_1\to\ell_2)\bigr),\ H_n\bigl(h(S\co\ell_2\to\ell_\infty)\bigr)\Bigr\}.
\]
Moreover, if $M,N\ge2n-1$ and $(I,J)$ with $\abs I=\abs J=2n-1$ maximizes $\prod_{k<n}\sigma_k(S_{IJ})$ among all $(2n-1)\times(2n-1)$ submatrices and $\widetilde L_{I,J}=S_{:,J}(S_{IJ})_n^+S_{I,:}$, then
\[
\norm{S-\widetilde L_{I,J}}_\C\;\le\;2\sqrt{2n}\,\min\Bigl\{h_n(S\co\ell_1\to\ell_2),\ h_n(S\co\ell_2\to\ell_\infty)\Bigr\}.
\]
\end{proposition}

\begin{proof}
For the minor $T$ in the proof of Theorem~\ref{thm:maxvol}, Lemma~\ref{lem:compress} with $(p,q)=(1,2)$ and $(p,q)=(2,\infty)$ gives $\sigma_k(T)\le\sqrt{n+1}\,h_k(S\co\ell_1\to\ell_2)$ and $\sigma_k(T)\le\sqrt{n+1}\,h_k(S\co\ell_2\to\ell_\infty)$ for $k\le n$, and that proof gives the first bound. For the second, Lemma~\ref{lem:compress} with the same $(p,q)$ gives $\sigma_n(\hat S)\le\sqrt{2n}\,h_n(S\co\ell_1\to\ell_2)$ and $\sigma_n(\hat S)\le\sqrt{2n}\,h_n(S\co\ell_2\to\ell_\infty)$ for the matrices $\hat S=S_{I\cup i,J\cup j}$ in the proof of Theorem~\ref{thm:over} with $r=c=2n-1$, and $\gamma_{2n-1,2n-1}=2$ gives the claim.
\end{proof}

For the tight frame above, all $h_k(S\co\ell_1\to\ell_2)\le1$, so the first bound of Proposition~\ref{prop:refined} is at most $(n+1)^{3/2}H_n(h(S\co\ell_1\to\ell_2))\le n+1$, whereas $(n+1)\sigma_n(S)=\sqrt{(n+1)N}$ and~\eqref{eq:dHH} gives $\sqrt N$. So the gain over~\eqref{eq:GT01} is $\sqrt{N/(n+1)}$, and over~\eqref{eq:dHH} it is $\sqrt N/(n+1)$.

More generally, Lemma~\ref{lem:compress} and the proof of Theorem~\ref{thm:maxvol} give, for $1\le p\le2\le q\le\infty$,
\[
\norm{S-L_{I,J}}_\C\;\le\;(n+1)^{1+1/p-1/q}\,H_n\bigl(h(S\co\ell_p\to\ell_q)\bigr),
\]
which interpolates between~\eqref{eq:dHH} for $p=q=2$ and Theorem~\ref{thm:maxvol} for $p=1$, $q=\infty$, and contains the first bound of Proposition~\ref{prop:refined}. The factors increase by $\sqrt{n+1}$ for each side that is not Hilbertian, while the benchmarks decrease by up to $\sqrt N$ resp.\ $\sqrt M$, see~\eqref{eq:xy}.

\section{Positive semidefinite matrices}\label{sec:psd}

If $S$ is symmetric positive semidefinite, then $\abs{\det S_{IJ}}^2\le\det S_{II}\det S_{JJ}$, so a maximal-volume pair can be chosen with $I=J$~\cite{cortinovis2020maximum}, and $L_{J,J}$ is the column Nystr\"om approximation, or partially pivoted Cholesky decomposition, with these pivots~\cite{chen2025randomly,epperly2026randomized}. We call the following algorithm \emph{maximal-volume Nystr\"om approximation}: for $m\ge n$, choose $J\subset\set{1,\dots,N}$ with $\abs J=m$ and
\[
\det S_{JJ}\;=\;\max\set{\det S_{J'J'}\co \abs{J'}=m},
\]
and output $L_{J,J}=S_{:,J}\,S_{JJ}^{-1}\,S_{J,:}$. Since $(J,J)$ is a maximal-volume pair, this is the maximal-volume skeleton of Sections~\ref{sec:det} and~\ref{sec:pseudo} for positive semidefinite matrices, and Theorem~\ref{thm:psd} improves Theorem~\ref{thm:maxvol} and the bounds of Section~\ref{sec:pseudo} for this class. It uses only $m$ columns of $S$ and their transposes as rows. For such principal cross approximations, Massei~\cite{massei2022some} proved the bound $(n+1)$ times the best rank-$n$ error in the nuclear norm.

For positive semidefinite matrices, the factor $(n+1)^2$ improves to order~$n$, for $m=n$ if the Hilbert numbers decay regularly, and for $m=2n-1$ in general. The bound is best expressed with the Hilbert numbers of a factor $A\co\ell_1^N\to\ell_2^{N'}$ of $S=A^\top A$, e.g.\ $A=S^{1/2}$; these do not depend on the choice of $A$, since two such factors differ by a partial isometry. The theorem is closely related to~\cite{neumayer2026sharp}, see Remark~\ref{rem:NU}.

\begin{theorem}\label{thm:psd}
Let $S\in\R^{N\times N}$ be positive semidefinite with $\rank S\ge m+1$, $S=A^\top A$, $m\ge n$, and let $J$, $\abs J=m$, maximize $\det S_{JJ}$. Then
\[
\begin{aligned}
\norm{S-L_{J,J}}_\C\;&\le\;(m+1)^2\Bigl(\sum_{k=0}^mh_k(A\co\ell_1\to\ell_2)^{-2}\Bigr)^{-1}\\
&\le\;(m+1)^2\Bigl(\sum_{k=0}^mh_k(S)^{-1}\Bigr)^{-1}\;\le\;\frac{(m+1)^2}{m-n+1}\,h_n(S).
\end{aligned}
\]
In particular, $\norm{S-L_{J,J}}_\C\le4n\,h_n(S)$ for $m=2n-1$, and $\norm{S-L_{J,J}}_\C\le(\beta+1)\,C\,(n+1)^{1-\beta}$ for $m=n$ if $h_k(S)\le C(k+1)^{-\beta}$ for $k\le n$.
\end{theorem}

\begin{proof}
\idea{This is the trace argument of de Hoog and Hegland~\cite{dehoog2023note} for positive definite matrices, which is also the first step in~\cite{binev2011convergence,neumayer2026sharp}, combined with the compression of Theorem~\ref{thm:maxvol}; the reduction to principal minors is from~\cite{cortinovis2020maximum}.}
The Schur complement $C=S-L_{J,J}$ is positive semidefinite, so $\abs{C_{st}}\le\sqrt{C_{ss}C_{tt}}$ and $\norm C_\C=\max_tC_{tt}$, and $C_{tt}=\det Y_t/\det S_{JJ}$ with $Y_t=S_{J\cup t,J\cup t}$ for $t\notin J$ (and $C_{tt}=0$ for $t\in J$) by the Schur complement formula before~\eqref{eq:ratio}. The diagonal entries of $\adj Y_t$ are principal $m\times m$ minors of $S$, hence at most $\det S_{JJ}$ by the choice of $J$, and, if $\det Y_t>0$,
\[
C_{tt}\;\le\;(m+1)\,\frac{\det Y_t}{\tr\adj Y_t}\;=\;\frac{m+1}{\tr Y_t^{-1}}\;=\;\frac{m+1}{\sum_{k=0}^{m}\lambda_k(Y_t)^{-1}} .
\]
Since $Y_t=A_{:,J\cup t}^\top A_{:,J\cup t}$, Lemma~\ref{lem:compress} with $p=1$, $q=2$, applied to $A$, gives $\lambda_k(Y_t)=\sigma_k(A_{:,J\cup t})^2\le(m+1)\,h_k(A\co\ell_1\to\ell_2)^2$, which gives the first bound. For the second, $h_k(A\co\ell_1\to\ell_2)^2\le h_k(S)$: if $E'\co\ell_2^{k+1}\to\ell_1^N$ is a contraction, then so is $E'^\top\co\ell_\infty^N\to\ell_2^{k+1}$, and $\sigma_k(E'^\top SE')=\sigma_k(AE')^2$. The third inequality follows from $\sum_{k\le m}h_k^{-1}\ge\sum_{k=n}^mh_k^{-1}\ge(m-n+1)/h_n$, the case $m=2n-1$ from $(2n)^2/n=4n$, and the case $m=n$ from $\sum_{k\le n}(k+1)^\beta\ge(n+1)^{\beta+1}/(\beta+1)$.
\end{proof}

For $m=n$ and regularly decaying $h_k$, and for $m=2n-1$ without any decay assumption, the error is of order $n\,h_n$. This cannot be improved by Lemma~\ref{lem:identity}, applied with $n$ resp.\ $2n-1$ in place of $n$, not even by arbitrary approximations of rank $n$ resp.\ $2n-1$.

\begin{remark}\label{rem:NU}
Neumayer and T.~Ullrich~\cite[Thm.~2.1]{neumayer2026sharp} recently proved a sharp oversampling bound for column selection in Hilbert spaces: for a bounded subset $\mathcal A$ of a Hilbert space and $m\ge n$,
\[
\tau_m(\mathcal A)\;\le\;\frac{m+1}{m-n+1}\,d_n(\mathcal A),
\]
where $d_n(\mathcal A)=\inf_{\dim V\le n}\sup_{a\in\mathcal A}\dist(a,V)$ is the Kolmogorov width and $\tau_m(\mathcal A)$ is the same quantity with $V$ restricted to spans of $m$ elements of $\mathcal A$. The bound holds for every $m$-element subset of maximal volume, the constant is best possible, and it yields optimal sampling recovery in the uniform norm with kernel $D$-optimal designs~\cite{neumayer2026sharp}. For $m=n$ the bound is due to Binev et al.~\cite[Thm.~4.1]{binev2011convergence}; for an $L_2$-version with volume sampling see Kressner, Ni and Uschmajew~\cite{kressner2023approximation}.

For the set $\mathcal A=\set{a_1,\dots,a_N}$ of columns of $A$, where $S=A^\top A$, a subset of maximal volume is given by the set $J$ of Theorem~\ref{thm:psd}, and $\norm{S-L_{J,J}}_\C=\max_j\dist_2(a_j,\spn\set{a_i\co i\in J})^2$. So their result bounds the error of the same algorithm, with the factor $(\frac{m+1}{m-n+1})^2$ and the benchmark $d_n(\mathcal A)^2$ instead of $\frac{(m+1)^2}{m-n+1}$ and $h_n(A\co\ell_1\to\ell_2)^2$. For $m=2n-1$, both are of order $n\,h_n(S)$ in the worst case, since $d_n(\mathcal A)\le\sqrt{e(n+1)}\,h_n(A\co\ell_1\to\ell_2)$~\cite{ullrich2026bounds}. For $m=n$, Theorem~\ref{thm:psd} can be better by a factor of order $n^2$, e.g.\ for $S=\Id_N$.

Their proof has two steps, both of which are also used in this note. First, the error is bounded by the trace of the inverse of a Gram matrix, as for positive definite matrices in de Hoog and Hegland~\cite{dehoog2023note}; this is also the first step in the proof of Theorem~\ref{thm:psd}. Second, the tail of the spectrum is estimated by the Eckart--Young theorem and the inequality between the harmonic and the arithmetic mean; for skeletons in the Chebyshev norm, this step goes back to Osinsky~\cite[Cor.~2.1, 2.2]{osinsky2025dissertation} and gives the bounds with $a_n$ in Section~\ref{sec:pseudo}. In Theorem~\ref{thm:psd}, the compression with all Hilbert numbers $h_k$ replaces the second step.

In terms of $S$ alone, $d_n(\mathcal A)^2$ is a restricted width, the error of the best approximation of rank $n$ from below,
\[
d_n(\mathcal A)^2\;=\;\min\set{\norm{S-K}_\C\co 0\preceq K\preceq S,\ \rank K\le n}\;\ge\;a_n(S).
\]
Indeed, $K=A^\top P_VA$ gives ``$\le$''. Conversely, by Douglas' lemma~\cite{douglas1966majorization} every admissible $K$ is of the form $A^\top QA$ with $0\preceq Q\preceq\Id$ and $\rank Q\le n$, and $Q\preceq P$ for the orthogonal projection $P$ onto the range of $Q$ gives ``$\ge$''.
\end{remark}

\section{Examples}\label{sec:examples}

We compare the bounds of Sections~\ref{sec:det}--\ref{sec:psd} for two examples.

\subsection{Maximal-volume skeletons}

Besides~\eqref{eq:GT01}--\eqref{eq:GT11}, there is the trivial bound $\norm{S-L_{I,J}}_\C\le(n+1)\norm{S}_\C$ for maximal-volume pairs of size $n$, obtained by expanding the minor in~\eqref{eq:ratio} along a row. We show that Theorem~\ref{thm:maxvol} can beat all four simultaneously by arbitrarily large factors. A large block with small entries has large singular values but contributes little to $h_n$, while slowly decaying diagonal entries make $a_n$ large but not $h_n$. The following example combines both effects.

\begin{proposition}\label{prop:example}
Let $n\in\N$, $\alpha>0$, $N\ge9n$, $D=\mathrm{diag}(1,2^{-\alpha},\dots,N^{-\alpha})$, let $H\in\set{\pm1}^{K\times K}$ be a Hadamard matrix with $K\ge n+1$ (e.g.\ $K$ a power of $2$), and
\[
S\;=\;\begin{pmatrix}D&0\\0&(n+1)^{-\alpha-1}H\end{pmatrix}.
\]
Then, with constants depending only on $\alpha$,
\begin{align*}
h_n(D)\;\asymp\;h_n(S)&\;\asymp\;(n+1)^{-\alpha-1},\qquad a_n(S)\;\asymp\;(n+1)^{-\alpha-1/2},\\
\sigma_n(S)&\;=\;\max\set{(n+1)^{-\alpha},\sqrt K\,(n+1)^{-\alpha-1}},\\
H_n(\sigma)&\;\asymp\;(n+1)^{-1/2}\,\sigma_n(S),
\end{align*}
and $\norm S_\C=1$. Moreover, $D$ and $S$ have the unique maximal-volume pair $(I,I)$ of size $n$ with $I=\set{1,\dots,n}$, and $\norm{D-L_{I,I}}_\C=\norm{S-L_{I,I}}_\C=(n+1)^{-\alpha}$.
\end{proposition}

The following table collects the bounds for $S$ with $K\ge(n+1)^2$, up to constants depending only on $\alpha$.
\begin{center}
\renewcommand{\arraystretch}{1.25}
\begin{tabular}{lll}
\hline
quantity & order & source\\
\hline
$\norm{S-L_{I,I}}_\C$ & $n^{-\alpha}$ & true error, Prop.~\ref{prop:example}\\
$a_n(S)$ & $n^{-\alpha-1/2}$ & best rank $n$, Prop.~\ref{prop:example}\\
$(n+1)\norm{S}_\C$ & $n$ & trivial\\
$(n+1)\,\sigma_n(S)$ & $\sqrt K\,n^{-\alpha}$ & \eqref{eq:GT01}\\
$(n+1)\,H_n(\sigma)$ & $\sqrt K\,n^{-\alpha-1/2}$ & \eqref{eq:dHH}\\
$(n+1)^2a_n(S)$ & $n^{3/2-\alpha}$ & \eqref{eq:GT11}\\
$(n+1)^2h_n(S)$ & $n^{1-\alpha}$ & Theorem~\ref{thm:maxvol}\\
$4n\,a_n(S)$ & $n^{1/2-\alpha}$ & \cite[Thm.~8]{osinsky2018pseudo}, $r=c=2n-1$\\
$2\sigma_n(S)$ & $\sqrt K\,n^{-\alpha-1}$ & \eqref{eq:OZ}, $r=c=2n-1$\\
$4n\,h_n(S)$ & $n^{-\alpha}$ & Theorem~\ref{thm:over}, $r=c=2n-1$\\
\hline
\end{tabular}
\end{center}

Thus Theorem~\ref{thm:maxvol} improves~\eqref{eq:GT01} and~\eqref{eq:dHH} by factors of order $\sqrt K/n$ and $\sqrt K/n^{3/2}$, \eqref{eq:GT11} by a factor of order $\sqrt n$, and the trivial bound by a factor of order $n^\alpha$; all of them tend to infinity for $n\to\infty$ and $K\ge n^4$, say. Still, Theorem~\ref{thm:maxvol} exceeds the true error of the maximal-volume skeleton by a factor of order~$n$, and this error exceeds $a_n(S)$ by a factor of order $\sqrt n$. The matrix $D$ shows that the factor of $h_n$ in Theorem~\ref{thm:maxvol} is at least of order~$n$ for regularly decaying Hilbert numbers, compared with $n^{3/2}$ in~\eqref{eq:maxvol-reg}; we do not know whether $n^{3/2}$ can be improved to $n$.

The example also illustrates Sections~\ref{sec:pseudo} and~\ref{sec:psd}. Since $D$ is positive semidefinite with $h_k(D)\asymp(k+1)^{-\alpha-1}$, Theorem~\ref{thm:psd} gives $\norm{D-L_{I,I}}_\C\lesssim(n+1)^{-\alpha}$, which is the true error up to a constant. For $S$ and $r=c=2n-1$, the bound $4n\,h_n(S)$ of Theorem~\ref{thm:over} is smaller than the bound of~\cite[Thm.~8]{osinsky2018pseudo} and than~\eqref{eq:OZ} by factors of order $\sqrt n$ and $\sqrt K/n$, and larger than $a_n(S)$ by a factor of order $\sqrt n$.

For the proof of Proposition~\ref{prop:example} we use a construction of many almost orthogonal vectors due to DeVore~\cite{devore2007deterministic}.

\begin{lemma}\label{lem:poly}
Let $p$ be a prime and $t\in\N$. There is a positive semidefinite matrix $X$ of order $p^{t+1}$ with $\rank X\le p^2$, unit diagonal, and off-diagonal entries in $[0,t/p]$. In particular, $a_{p^2}(\Id_{p^{t+1}})\le t/p$.
\end{lemma}

\begin{proof}
For each polynomial $f$ over $\mathbb F_p$ of degree at most $t$, let $v_f\in\R^{\mathbb F_p\times\mathbb F_p}$ be $p^{-1/2}$ times the indicator vector of the graph $\set{(x,f(x))\co x\in\mathbb F_p}$. Then $\norm{v_f}_2=1$, and $\langle v_f,v_g\rangle=\#\set{x\co f(x)=g(x)}/p\le t/p$ for $f\ne g$, since $f-g$ has at most $t$ zeros. Let $X$ be the Gram matrix of the $p^{t+1}$ vectors $v_f$.
\end{proof}

\begin{proof}[Proof of Proposition~\ref{prop:example}]
Let $d_j=j^{-\alpha}$. A nonzero $n\times n$ minor of $S$ consists of an $\ell\times\ell$ minor of the second block and a principal minor of $D$ of order $n-\ell$, for some $0\le\ell\le n$. By Hadamard's inequality, the former is at most $(\sqrt\ell\,(n+1)^{-\alpha-1})^\ell$ in modulus, and the latter at most $\prod_{j\le n-\ell}d_j$. For $\ell\ge1$, $(\sqrt\ell\,(n+1)^{-\alpha-1})^\ell<(n+1)^{-\alpha\ell}\le\prod_{n-\ell<j\le n}d_j$, so, since the $d_j$ are decreasing, the volume is maximal only for $\ell=0$ and $J=I$. Then $S-L_{I,I}$ is the block-diagonal matrix with blocks $\mathrm{diag}(0,\dots,0,d_{n+1},\dots,d_N)$ and $(n+1)^{-\alpha-1}H$, with Chebyshev norm $d_{n+1}=(n+1)^{-\alpha}$, and the same holds for $D$.

The singular values of $S$ are the $d_j$ and, $K$ times, $s=\sqrt K(n+1)^{-\alpha-1}$, since $H^\top H=K\Id_K$. Since $N,K\ge n+1$, we have $\sigma_k(S)=\max\set{(k+1)^{-\alpha},s}$ for $k\le n$. The lower bound for $H_n(\sigma)$ is~\eqref{eq:Hbounds}, and the upper bound follows since the at least $\frac{n+1}2$ indices $k\le n$ with $k+1\ge\frac{n+1}2$ satisfy $\sigma_k(S)\le2^\alpha\sigma_n(S)$.

Lemma~\ref{lem:compress} with $I=J=\set{1,\dots,n+1}$, applied to $S$ and to $D$, gives $h_n(S),h_n(D)\ge d_{n+1}/(n+1)=(n+1)^{-\alpha-1}$. Conversely, $h_n(S)\le h_n(D)+h_0\bigl((n+1)^{-\alpha-1}H\bigr)=h_n(D)+(n+1)^{-\alpha-1}$ by additivity, since $h_0=\norm{\cdot}_\C$, and $h_n(D)\lesssim(n+1)^{-\alpha-1}$ is known~\cite{linde1985snumbers}.

For the lower bound on $a_n(S)$, $a_n(S)\ge a_n(D_{9n})$, where $D_{9n}$ is the leading $9n\times9n$ block of $D$, since restricting a rank-$n$ approximation to a submatrix keeps its rank~\cite[Lemma~5]{georgieva2017best}. If $\norm{D_{9n}-X}_\C\le\eta$ and $\rank X\le n$, then $\norm{\Id_{9n}-D_{9n}^{-1}X}_\C\le(9n)^\alpha\eta$, so $a_n(D_{9n})\ge(9n)^{-\alpha}a_n(\Id_{9n})$. Finally, $a_n(\Id_N)>\frac1{3\sqrt n}$ for $N\ge9n$: if $\rank X\le n$ and $\norm{\Id_N-X}_\C\le\delta=\frac1{3\sqrt n}$, then $\tr X\ge N(1-\delta)$ and $\norm{X}_{\mathrm F}^2\le N(1+\delta)^2+N^2\delta^2$, and $(\tr X)^2\le n\norm{X}_{\mathrm F}^2$ gives $\frac{36}{81}N^2\le N^2(1-\delta)^2\le nN(1+\delta)^2+\frac{N^2}9\le\frac{25}{81}N^2$, a contradiction.

For the upper bound on $a_n(S)$ we may assume $n\ge8$, since $a_n(S)\le\norm S_\C=1$. Let $n_0=\lfloor n/2\rfloor$, $t=\lceil1+1/\alpha\rceil$, and let $p$ be a prime with $\frac12\sqrt{n/2}<p\le\sqrt{n/2}$, which exists by Bertrand's postulate. With $X$ from Lemma~\ref{lem:poly}, $m=p^{t+1}$ and $D_1=\mathrm{diag}(d_j\co n_0<j\le\min\set{n_0+m,N})$, let $Z$ be the block-diagonal matrix with blocks $\mathrm{diag}(d_1,\dots,d_{n_0})$, $D_1^{1/2}X'D_1^{1/2}$ and $0$, where $X'$ is the leading principal submatrix of $X$ of the order of $D_1$. Then $\rank Z\le n_0+p^2\le n$. The matrix $S-Z$ vanishes on the first $n_0$ indices and on the diagonal of the second block, its off-diagonal entries in the second block are at most $d_{n_0+1}\,t/p\le2^{\alpha+3/2}\,t\,n^{-\alpha-1/2}$, its entries on the remaining diagonal of $D$ are at most $m^{-\alpha}\le(n/8)^{-\alpha(t+1)/2}\le8^{\alpha+1/2}n^{-\alpha-1/2}$, and the entries of the flat block are $(n+1)^{-\alpha-1}$. Hence $a_n(S)\lesssim n^{-\alpha-1/2}$.
\end{proof}

\subsection{Wide and tall matrices}

For the second example we use that the Hilbert numbers are worst-case weighted singular values. For a probability vector $\mu$ let $D_\mu=\mathrm{diag}(\mu)$.

\begin{lemma}\label{lem:weighted}
For every $S\in\R^{M\times N}$ and $n\in\N$,
\[
\sup_{\mu,\nu}\sigma_n\bigl(D_\mu^{1/2}SD_\nu^{1/2}\bigr)\;\le\;h_n(S)\;\le\;\frac\pi2\,\sup_{\mu,\nu}\sigma_n\bigl(D_\mu^{1/2}SD_\nu^{1/2}\bigr),
\]
where the suprema are over probability vectors $\mu\in\R^M$ and $\nu\in\R^N$. Similarly,
\[
\sup_\nu\sigma_n\bigl(SD_\nu^{1/2}\bigr)\;\le\;h_n(S\co\ell_1\to\ell_2)\;\le\;\sqrt{\pi/2}\,\sup_\nu\sigma_n\bigl(SD_\nu^{1/2}\bigr),
\]
and the same holds for $h_n(S\co\ell_2\to\ell_\infty)$ with $D_\mu^{1/2}S$ in place of $SD_\nu^{1/2}$.
\end{lemma}

\begin{proof}
Let $U,V$ contain the top $n+1$ left and right singular vectors of $D_\mu^{1/2}SD_\nu^{1/2}$. By the Cauchy--Schwarz inequality, $B=U^\top D_\mu^{1/2}$ and $A=D_\nu^{1/2}V$ are contractions $\ell_\infty^M\to\ell_2^{n+1}$ and $\ell_2^{n+1}\to\ell_1^N$, and $BSA$ is the diagonal matrix of the top $n+1$ singular values, which gives the lower bound. Conversely, by the little Grothendieck theorem and Pietsch's factorization theorem~\cite{pietsch1987eigenvalues,pisier2012grothendieck}, every contraction $B\co\ell_\infty^M\to\ell_2^{n+1}$ satisfies $\norm{Bx}_2\le\sqrt{\pi/2}\,\norm{D_\mu^{1/2}x}_2$ for some probability vector $\mu$, i.e.\ $B=\widetilde BD_\mu^{1/2}$ with $\norm{\widetilde B}_{2\to2}\le\sqrt{\pi/2}$. The same applies to $A^\top\co\ell_\infty^N\to\ell_2^{n+1}$. Hence $\sigma_n(BSA)\le\frac\pi2\,\sigma_n(D_\mu^{1/2}SD_\nu^{1/2})$. For the one-sided versions, only one of the two factorizations is needed.
\end{proof}

So $h_n(S)$ is small if all weighted versions of $S$ have small singular values, whereas $\sigma_n(S)$ corresponds to uniform weights up to the factor $\sqrt{NM}$, see~\eqref{eq:xy}.

Since $h_n(S)\le h_n(S\co\ell_1\to\ell_2)$, the first bound of Proposition~\ref{prop:refined} can improve Theorem~\ref{thm:maxvol} by at most the factor $\sqrt{n+1}$. The following example attains this gain and at the same time beats~\eqref{eq:GT01}--\eqref{eq:GT11} and the trivial bound. The mechanism is that the only small singular direction of the diagonal block is a coordinate direction, for which the row weights in $h_n(S)$ cost a factor $\sqrt{n+1}$, while the flat block has large singular values but only $n+1$ rows.

\begin{proposition}\label{prop:mixed-example}
Let $n\in\N$, $0<\delta\le\frac1{n+1}$, $K\ge n+1$, let $Y=\mathrm{diag}(1,\dots,1,\delta)\in\R^{(n+1)\times(n+1)}$, let $W\in\set{\pm1}^{(n+1)\times K}$ consist of $n+1$ rows of a Hadamard matrix of order $K$, and
\[
S\;=\;\begin{pmatrix}Y&0\\0&\delta(n+1)^{-1/2}W\end{pmatrix}.
\]
Then
\begin{gather*}
\tfrac\delta2\;\le\;h_n(S)\;\le\;a_n(S)\;\le\;\delta,\qquad \tfrac\delta2\;\le\;h_n(S\co\ell_1\to\ell_2)\;\le\;(1+\sqrt{\pi/2})\,\delta,\\
\sigma_n(S)\;\ge\;\delta\sqrt{K/(n+1)},\qquad H_n(\sigma)\;\ge\;\delta\sqrt K/(n+1),
\end{gather*}
and $\norm S_\C=1$.
\end{proposition}

\begin{proof}
Let $d=(1,\dots,1,\delta)$ be the diagonal of $Y$ and $F$ the second block. By additivity and the ideal property, $h_n(S\co\ell_1\to\ell_2)\le h_n(Y\co\ell_1\to\ell_2)+h_0(F\co\ell_1\to\ell_2)$. Here $h_0(F\co\ell_1\to\ell_2)=\norm{F}_{1\to2}$ is the largest column norm of $F$, i.e.\ $\delta$. By Lemma~\ref{lem:weighted}, $h_n(Y\co\ell_1\to\ell_2)\le\sqrt{\pi/2}\,\sup_\nu\min_jd_j\sqrt{\nu_j}$, and $\min_jd_j\sqrt{\nu_j}\le(\sum_jd_j^{-2})^{-1/2}\le\delta$ for every probability vector $\nu$. Moreover, $h_n(S)\le h_n(S\co\ell_1\to\ell_2)$, since contractions $\ell_\infty\to\ell_2$ are also contractions $\ell_2\to\ell_2$, and $Z=\mathrm{diag}(1,\dots,1,0)\oplus0$ has rank $n$ and $\norm{S-Z}_\C=\delta$, so $a_n(S)\le\delta$. For the lower bound, $h_n(S)\ge h_n(Y)$, since $Y$ is a block of $S$, and Lemma~\ref{lem:weighted} with $\mu=\nu$, $\mu_j\propto d_j^{-1}$, gives $h_n(Y)\ge(\sum_jd_j^{-1})^{-1}=(n+\delta^{-1})^{-1}\ge\frac\delta2$; moreover $h_n(S)\le a_n(S)$. Finally, $F$ has $n+1$ orthogonal rows of norm $\delta\sqrt{K/(n+1)}$, so $\sigma_n(S)\ge\delta\sqrt{K/(n+1)}$ and $H_n(\sigma)\ge\sigma_n(S)/\sqrt{n+1}\ge\delta\sqrt K/(n+1)$ by~\eqref{eq:Hbounds}.
\end{proof}

For this matrix, Proposition~\ref{prop:refined} gives
\begin{align*}
\norm{S-L_{I,J}}_\C&\;\le\;(n+1)^{3/2}H_n\bigl(h(S\co\ell_1\to\ell_2)\bigr)\;\lesssim\;n^{3/2}\delta,\\
\norm{S-\widetilde L_{I,J}}_\C&\;\le\;2\sqrt{2n}\,h_n(S\co\ell_1\to\ell_2)\;\lesssim\;\sqrt n\,\delta
\end{align*}
for maximal-volume skeletons and for pseudo-skeletons with $r=c=2n-1$, respectively. In comparison, Theorem~\ref{thm:maxvol} and~\eqref{eq:GT11} are of order $n^2\delta$, \eqref{eq:GT01} and~\eqref{eq:dHH} are at least $\delta\sqrt{K(n+1)}$ and $\delta\sqrt K$, the trivial bound is $n+1\ge(n+1)^2\delta$, Theorem~\ref{thm:over} gives $4n\,h_n(S)\ge2n\delta$, and~\eqref{eq:OZ} gives $2\sigma_n(S)\ge2\delta\sqrt{K/(n+1)}$. So both bounds of Proposition~\ref{prop:refined} gain a factor of order $\sqrt n$ over Theorems~\ref{thm:maxvol} and~\ref{thm:over}, and the gains over the other bounds tend to infinity for $n\to\infty$ and $K\ge n^4$, say.

\section{Implementation}\label{sec:impl}

All bounds of Sections~\ref{sec:det}--\ref{sec:psd} hold, with an additional factor $\rho\ge1$, for pairs that are only locally maximal in the following sense, introduced by Miranian and Gu~\cite{miranian2003strong}: a pair $(I,J)$ of size $n$ is \emph{$\rho$-locally maximal} if $\abs{\det S_{I'J'}}\le\rho\,\abs{\det S_{IJ}}$ for all pairs $(I',J')$ obtained from $(I,J)$ by exchanging at most one row and at most one column. Indeed, for $i\notin I$ and $j\notin J$, the $n\times n$ minors of $\widetilde S=S_{I\cup i,J\cup j}$ are of this form, so the cofactor estimate in the proof of Theorem~\ref{thm:maxvol}, applied to $\widetilde S$ instead of $T$, gives
\[
\abs{(S-L_{I,J})_{ij}}\;=\;\frac{\abs{\det\widetilde S}}{\abs{\det S_{IJ}}}\;\le\;\rho\,(n+1)\Bigl(\sum_{k=0}^n\sigma_k(\widetilde S)^{-2}\Bigr)^{-1/2},
\]
and the compression of $\widetilde S$ gives Theorem~\ref{thm:maxvol} and the first bound of Proposition~\ref{prop:refined} with the additional factor $\rho$. For Theorem~\ref{thm:psd} it suffices that no exchange of a single index increases $\det S_{JJ}$ by more than the factor $\rho$, since the diagonal entries of $\adj Y_t$ are principal minors of this form; such pivots are computed by strong rank-revealing Cholesky factorizations~\cite{gu2004strong}. For Theorem~\ref{thm:over}, it suffices that the projective volume is maximal among the submatrices that differ from $S_{IJ}$ in at most one row and at most one column, and a factor $\rho$ in the projective volume gives the factor $\rho$ in the bound~\cite[Cor.~3 and~4]{osinsky2018pseudo}. Osinsky~\cite{osinsky2023polynomial} showed that a $3\rho$-locally maximal pair can be found with $\order(MNn(\log n+\log_\rho n))$ operations. Together with Theorem~\ref{thm:maxvol}, this gives a polynomial-time algorithm with Chebyshev-norm error at most $3\rho(n+1)^2h_n(S)$.

As mentioned in the introduction, exact maximization of the volume is NP-hard~\cite{ccivril2009selecting}, and so is the computation of the benchmark $a_n(S)$, already for $n=1$~\cite{gillis2019lowrank}. In practice one uses local search by single row and column swaps (maxvol~\cite{goreinov2010how}, with rectangular variants~\cite{mikhalev2018rectangular}), which gives local maximality only for separate exchanges of rows and columns, greedy pivoting (adaptive cross approximation, complete pivoting~\cite{bebendorf2000approximation,tyrtyshnikov2000incomplete}), for which the known Chebyshev-norm bounds grow exponentially in $n$~\cite{cortinovis2020maximum}, or, for positive semidefinite matrices, pivoted Cholesky decompositions and their randomized version~\cite{massei2022some,chen2025randomly}. These methods access only a few rows and columns of $S$ and work well in practice.

Random selection gives bounds in the Frobenius norm. For volume sampling, i.e.\ $(I,J)$ with probability proportional to $\det(S_{IJ})^2$, which can be implemented in polynomial time~\cite{deshpande2010efficient,derezinski2021determinantal}, we have $\E\norm{S-L_{I,J}}_{\mathrm F}^2\le(n+1)^2\sum_{k\ge n}\sigma_k^2$~\cite{deshpande2006matrix,zamarashkin2018existence}, and more rows and columns or other cores improve the factor~\cite{guruswami2012optimal,cortinovis2020low,dehoog2025determinant,boutsidis2014optimal}. For positive semidefinite matrices, randomly pivoted Cholesky with about $n/\eps$ pivots, up to lower-order terms, gives $\E\norm{S-L}_\C\le(1+\eps)\sum_{k\ge n}\sigma_k$~\cite{chen2025randomly}, a Chebyshev-norm bound with the tail of all singular values instead of a single benchmark such as $h_n$.

\providecommand{\bysame}{\leavevmode\hbox to3em{\hrulefill}\thinspace}
\providecommand{\MR}{\relax\ifhmode\unskip\space\fi MR }
\providecommand{\MRhref}[2]{%
  \href{http://www.ams.org/mathscinet-getitem?mr=#1}{#2}
}
\providecommand{\href}[2]{#2}
\paragraph{Acknowledgements.}
This research was funded in whole or in part by the Austrian Science Fund (FWF) 10.55776/PAT3265626. It was also supported by the Austrian Research Promotion Agency (FFG) through the project FO999921407 (HDcode) funded by the European Union via NextGenerationEU. AI tools were used for all aspects of this work, including literature search, proofs and writing; all results were carefully checked and revised, and all references were verified by the author.

\end{document}